\documentclass[11pt,a4paper]{article}
\usepackage[T1]{fontenc}
\usepackage{lmodern}
\usepackage[margin=1in]{geometry}
\usepackage{amsmath,amssymb,amsthm}
\usepackage{microtype}
\usepackage{enumitem}
\usepackage{cite}
\usepackage[hidelinks]{hyperref}
\hypersetup{pdftitle={Variance Reduction Note 9: The Convergence of SARAH},pdfauthor={Kamran Fareed and Alina Lodhi}}
\newtheorem{assumption}{Assumption}
\newtheorem{lemma}{Lemma}
\newtheorem{theorem}{Theorem}
\newcommand{\E}{\mathbb{E}}
\newcommand{\R}{\mathbb{R}}
\newcommand{\norm}[1]{\left\|#1\right\|}
\newcommand{\ip}[2]{\left\langle #1,#2\right\rangle}
\newcommand{\eps}{\varepsilon}
\setlist[itemize]{leftmargin=1.4em,itemsep=2pt,topsep=4pt,parsep=0pt}
\title{Variance Reduction Note 9: The Convergence of SARAH}
\author{Kamran Fareed \qquad Alina Lodhi\\
University of Agriculture Faisalabad\\
{\small kamrafareed96@gmail.com \qquad xieyunqi27@gmail.com}}
\date{}

\begin{document}
\maketitle
\vspace{-2em}
\begin{abstract}
In the stochastic recursive gradient algorithm (SARAH), the search
direction can converge to zero while the expected squared norm of the
true gradient stays bounded away from zero. We show how this happens
on a two-component quadratic and explain the role of full-gradient
restarts. For smooth convex components, the decrease in the squared
norm of the search direction bounds the sum of its squared increments
along every sample path. We use this inequality to control the
mean-square estimation error within an epoch. For a strongly convex
average objective, we give a fixed step size and an epoch length
that reduce the expected squared gradient norm by at least half from
one restart point to the next. We use a uniformly selected iterate as the
next restart point. We also compute the expected cost of selecting
that iterate in advance.
\end{abstract}

\section{Following changes in the gradient}
Consider the finite sum
\begin{equation}\label{eq:objective}
 F(x)=\frac1n\sum_{i=1}^n f_i(x),\qquad x\in\R^d .
\end{equation}
SARAH, introduced by Nguyen, Liu, Scheinberg, and Tak\'a\v{c}
\cite{sarah2017}, and SVRG \cite{svrg2013} both begin each epoch
with a full gradient. The two methods differ in
how they estimate subsequent changes in the gradient. SVRG
compares the current iterate with a fixed reference point. SARAH
compares consecutive iterates and adds each estimated change to the
previous direction. For any sequence $x_0,\ldots,x_t$, the exact
gradient satisfies
\[
 \nabla F(x_t)=\nabla F(x_0)
     +\sum_{j=1}^t[\nabla F(x_j)-\nabla F(x_{j-1})].
\]
For each difference in this sum, SARAH draws a fresh index and
evaluates the same component gradient at both endpoints. When the
endpoints are close, the difference can be accurate even if each
component gradient is a poor estimate of the full gradient. An error
in any one difference, however, enters every subsequent estimate in
the epoch. How large can the accumulated error become?

In Note~2, the analysis of SPIDER \cite{spider2018} used a bound on
the length of each normalized step to control the error between
refreshes. Here we use a fixed step size and sample one component per
difference. Convexity lets us relate the change in the direction at
each step to the decrease in its squared norm. Summing these decreases
will give an error bound that holds throughout the epoch.

\begin{assumption}\label{ass:problem}
Each $f_i:\R^d\to\R$ is convex and differentiable, with an
$L$-Lipschitz gradient for a common $L>0$. The average $F$ is
$\mu$-strongly convex, with $0<\mu\leq L$. Write $x_\star$ for its
unique minimizer, $h(x)=F(x)-F(x_\star)$ for the objective gap,
and $\kappa=L/\mu$ for the condition number. All norms are Euclidean.
\end{assumption}
Only the average must be strongly convex. Different components may
supply curvature in different coordinates, and individual gradients
may be nonzero at $x_\star$.

\paragraph{One epoch and its output.}
Fix a deterministic starting point $w_0$, a step size $\eta>0$,
and a positive integer $m$. At the start of epoch $s$, set $x_0=w_s$,
compute $v_0=\nabla F(x_0)$, and take the step $x_1=x_0-\eta v_0$.
For $t=1,\ldots,m-1$, draw $i_t$ uniformly from $\{1,\ldots,n\}$,
independently of the past, and set
\begin{align}
 v_t&=v_{t-1}+\nabla f_{i_t}(x_t)-\nabla f_{i_t}(x_{t-1}),
                                               \label{eq:recursion}\\
 x_{t+1}&=x_t-\eta v_t.                        \label{eq:update}
\end{align}
Draw $J_s$ uniformly from $\{0,\ldots,m-1\}$, independently of the
inner trajectory, and set $w_{s+1}=x_{J_s}$. Return $w_S$ after
$S$ epochs.

With this convention, $m$ counts all directions, including the exact
one. Each of the $m$ points $x_0,\ldots,x_{m-1}$ at which we form
a direction is eligible for selection. The final step produces
$x_m$, which enters the descent proof. If $m=1$, the only possible
choice is $w_{s+1}=w_s$.

\paragraph{Conditional bias.}
Let $\mathcal F_t=\sigma(w_s,i_1,\ldots,i_t)$ denote the history
through the $t$th inner draw, with $\mathcal F_0=\sigma(w_s)$.
Just before drawing $i_t$, we know $x_{t-1}$, $x_t$, and $v_{t-1}$.
For $t\geq1$, write $\E_t$ for expectation conditional on
$\mathcal F_{t-1}$. Write the error and the two increments as
\[
 e_t=v_t-\nabla F(x_t),\qquad
 d_t=v_t-v_{t-1},\qquad
 g_t=\nabla F(x_t)-\nabla F(x_{t-1})\quad(t\geq1),
\]
with $e_0=0$. The sampled increment has conditional mean
$\E_t d_t=g_t$. Subtracting the true gradient from
\eqref{eq:recursion} gives
\begin{equation}\label{eq:bias}
 e_t=e_{t-1}+d_t-g_t,\qquad
 \E_t e_t=e_{t-1},\qquad
 \E_t v_t=\nabla F(x_t)+e_{t-1}.
\end{equation}
Thus $(e_t)$ is a martingale with respect to $(\mathcal F_t)$
within the epoch. Conditional on the starting point alone, $e_t$
has mean zero. Conditional on the history just before the draw,
its mean is the realized error $e_{t-1}$. This distinction matters
when an inner product involves both $v_t$ and a vector determined
by the previous draws.

\section{How much error can an epoch accumulate?}
Write $\E_w$ for expectation conditional on the starting point $w=x_0$.
In the expansion of $\norm{e_t}^2$ from \eqref{eq:bias}, the cross
term between $e_{t-1}$ and $d_t-g_t$ has conditional mean zero.
The remaining contribution from the new draw is
$\E_t\norm{d_t-g_t}^2=\E_t\norm{d_t}^2-\norm{g_t}^2$.
Taking expectations given $w$ and summing over the first $t$ draws
yields
\begin{equation}\label{eq:identity}
 \E_w\norm{e_t}^2=
 \sum_{j=1}^t\left(\E_w\norm{d_j}^2-\E_w\norm{g_j}^2\right).
\end{equation}
Each summand is the expected conditional variance of a sampled
increment. Hence the mean-square error is nondecreasing within an
epoch, although the error on a particular trajectory may fall.
To bound the entire sum, we track how much the direction changes
as its norm decreases.

\begin{lemma}[Decrease in the squared norm of the direction]\label{lem:direction}
Suppose the components in \eqref{eq:objective} are convex and
$L$-smooth. If $0<\eta<2/L$, then for every sample path and
$1\leq t<m$,
\begin{equation}\label{eq:energy}
 \left(\frac{2}{\eta L}-1\right)\norm{d_t}^2
 \leq \norm{v_{t-1}}^2-\norm{v_t}^2 .
\end{equation}
If $v_0=\nabla F(w)$, then for $0\leq t<m$,
\begin{equation}\label{eq:bound}
 \E_w\norm{e_t}^2
 \leq\frac{\eta L}{2-\eta L}
 \left(\norm{\nabla F(w)}^2-\E_w\norm{v_t}^2\right).
\end{equation}
\end{lemma}
\begin{proof}
The gradient of a convex $L$-smooth function $f$ satisfies the
cocoercivity inequality
\[
 \norm{\nabla f(x)-\nabla f(y)}^2
 \leq L\ip{\nabla f(x)-\nabla f(y)}{x-y}.
\]
To prove it, subtract the affine tangent to $f$ at $y$ and write
$\psi(x)=f(x)-f(y)-\ip{\nabla f(y)}{x-y}$. Convexity gives
$\psi\geq0$. Applying the smoothness inequality to $\psi$ at
$x-\nabla\psi(x)/L$ gives $\norm{\nabla\psi(x)}^2\leq2L\psi(x)$.
Interchange $x$ and $y$ and add the two inequalities to obtain the
claim.

Apply this inequality to $f_{i_t}$ at $x_t$ and $x_{t-1}$. The
gradient difference is $d_t$ and $x_t-x_{t-1}=-\eta v_{t-1}$, so
$2\ip{d_t}{v_{t-1}}\leq-2\norm{d_t}^2/(\eta L)$. Expanding
$\norm{v_t}^2=\norm{v_{t-1}+d_t}^2$ proves \eqref{eq:energy}.
Summing over $j=1,\ldots,t$ gives
\[
 \sum_{j=1}^t\norm{d_j}^2
 \leq \frac{\eta L}{2-\eta L}
       \bigl(\norm{v_0}^2-\norm{v_t}^2\bigr).
\]
Take expectations, substitute this bound into \eqref{eq:identity},
and drop the terms $-\E_w\norm{g_j}^2$ to obtain \eqref{eq:bound}.
For $t=0$ both sides vanish.
\end{proof}

Equation~\eqref{eq:energy} holds for each sampled index, whereas
\eqref{eq:bound} uses cancellation in expectation. Notice what
happens as $\E_w\norm{v_t}^2$ decreases. The upper bound on the
mean-square error increases, so a small direction alone tells us
little about the size of the true gradient.

\subsection*{A two-component calculation}
On the real line, take $f_1(x)=x^2/2+x$ and $f_2(x)=3x^2/2-x$.
Then $F(x)=x^2$, $\nabla F(x)=2x$, $L=3$, and $\mu=2$.
The linear terms cancel in each sampled gradient difference.
Let $a_t\in\{1,3\}$ be the curvature of the component drawn at
step $t$. Equation~\eqref{eq:recursion} becomes
\begin{equation}\label{eq:scalar}
 v_t=(1-\eta a_t)v_{t-1},\qquad
 e_t-e_{t-1}=-\eta(a_t-2)v_{t-1}.
\end{equation}
Start at $w=3$ with $\eta=1/6$. Since $v_0=6$, the first step
gives $x_1=2$. If $a_1=1$, then $v_1=5$, $e_1=1$, and $x_2=7/6$.
If $a_1=3$, then $v_1=3$, $e_1=-1$, and $x_2=3/2$.
The first two draws give four equally likely outcomes.
\[
\begin{array}{cc|cccc}
 a_1&a_2&v_1&v_2&\nabla F(x_2)&e_2\\ \hline
 1&1&5&25/6&7/3&11/6\\
 1&3&5& 5/2&7/3& 1/6\\
 3&1&3& 5/2&3  &-1/2\\
 3&3&3& 3/2&3  &-3/2
\end{array}
\]
Conditional on $a_1=1$, the first two rows give a mean direction
of $10/3$. Subtracting the true gradient $7/3$ gives the previous
error $1$, as predicted by \eqref{eq:bias}. Conditional on $a_1=3$,
the mean error is $-1$. Averaging all four rows gives
$\E_w e_2=0$ and $\E_w e_2^2=53/36$. The increase from
$\E_w e_1^2=1$ is exactly $\eta^2\E_w v_1^2=17/36$, the expected
conditional variance of the second increment. In every row the
direction shrinks. Yet the absolute error rises from $1$ to $11/6$
in the first row and falls from $1$ to $1/6$ in the second.

What happens if we keep taking steps with $\eta=1/6$ and never
restart? The independent multipliers in \eqref{eq:scalar} give
$\E_w v_t^2=36r^t$, where
$r=\tfrac12[(5/6)^2+(1/2)^2]=17/36$. Since the conditional variance
of each error increment is $v_{t-1}^2/36$, we have
\[
 \E_w e_t^2=\sum_{j=0}^{t-1}r^j=\frac{1-r^t}{1-r}.
\]
On every sample path, $|v_t|\leq6(5/6)^t$ tends to zero. To recover
the true gradient, write $\nabla F(x_t)=v_t-e_t$. By Cauchy--Schwarz,
$|\E_w(v_te_t)|\leq(\E_w v_t^2\,\E_w e_t^2)^{1/2}\to0$.
The limiting mean-square gradient is therefore
\[
 \lim_{t\to\infty}\E_w|\nabla F(x_t)|^2
 =\lim_{t\to\infty}\E_w e_t^2=\frac{36}{19}.
\]
Here $\eta=1/6=1/(2L)$, the step size in Theorem~\ref{thm:epoch}.
The positive limit arises when we omit the full-gradient restarts.

At $\eta=1/3$, which still satisfies Lemma~\ref{lem:direction},
the direction can vanish after a single draw. Starting again from
$3$ gives $x_1=1$. If $a_1=3$, then $v_1=0$ even though
$\nabla F(x_1)=2$. Every subsequent gradient difference is zero,
so the iterate stays at $1$ until the next restart. SARAH+
\cite{sarah2017} uses the direction norm to decide when to end
an inner loop. This example explains why a restart can be useful
precisely when the direction is small. Restarting at the
stalled point restores the exact direction $2$.

\section{Contraction from one restart point to the next}
To account for the conditional bias in \eqref{eq:bias}, we keep
the estimation error in the descent inequality. Smoothness of $F$
and the identity
$2\ip{\nabla F(x_t)}{v_t}=
\norm{\nabla F(x_t)}^2+\norm{v_t}^2-\norm{e_t}^2$ give
\begin{equation}\label{eq:descent}
 F(x_{t+1})\leq F(x_t)
 -\frac{\eta}{2}\norm{\nabla F(x_t)}^2
 -\frac{\eta}{2}(1-L\eta)\norm{v_t}^2
 +\frac{\eta}{2}\norm{e_t}^2 .
\end{equation}
This inequality holds along every trajectory. We can now take
expectations and apply Lemma~\ref{lem:direction} to the last term.

\begin{theorem}[Expected squared gradient norm at a restart point]\label{thm:epoch}
Under Assumption~\ref{ass:problem}, let $0<\eta<1/L$ and define
\begin{equation}\label{eq:rho}
 \rho=\frac{1}{\mu\eta m}+\frac{\eta L}{2-\eta L}.
\end{equation}
If $\rho<1$, then after $S$ epochs,
\[
 \E\norm{\nabla F(w_S)}^2
 \leq \rho^S\norm{\nabla F(w_0)}^2 .
\]
In particular, $\eta=1/(2L)$ and $m=\lceil12\kappa\rceil$ give
$\rho\leq1/2$.
\end{theorem}
\begin{proof}
Condition on $w_s=w$ and sum \eqref{eq:descent} over
$t=0,\ldots,m-1$. The objective differences telescope, leaving
$F(w)-F(x_m)\leq h(w)$. Since $1-L\eta>0$, we may drop the
nonpositive term involving $\norm{v_t}^2$. By \eqref{eq:bound},
each $\E_w\norm{e_t}^2$ is at most
$\eta L\norm{\nabla F(w)}^2/(2-\eta L)$. Taking expectations
and dividing by $\eta m/2$ gives
\[
 \frac1m\sum_{t=0}^{m-1}\E_w\norm{\nabla F(x_t)}^2
 \leq\frac{2h(w)}{\eta m}
       +\frac{\eta L}{2-\eta L}\norm{\nabla F(w)}^2 .
\]
By the uniform, independent choice of $J_s$, the left-hand side is
$\E_w\norm{\nabla F(w_{s+1})}^2$.

By strong convexity, $F(y)$ is bounded below for every $y$ by
$F(w)+\ip{\nabla F(w)}{y-w}+\mu\norm{y-w}^2/2$.
Minimizing this quadratic in $y$ gives
$F(x_\star)\geq F(w)-\norm{\nabla F(w)}^2/(2\mu)$.
Substituting $2h(w)\leq\norm{\nabla F(w)}^2/\mu$ yields
$\E_w\norm{\nabla F(w_{s+1})}^2\leq\rho\norm{\nabla F(w)}^2$.
Iterating this conditional bound proves the claim. For the stated
parameters, the first term in \eqref{eq:rho} is at most $1/6$ and
the second equals $1/3$.
\end{proof}

\paragraph{Choosing the epoch length.}
Only the first term in \eqref{eq:rho} decreases as $m$ grows.
It comes from dividing the initial objective gap by the number of
steps. The second term comes from the bound on the estimation error
within the epoch. For a fixed step size $\eta$ and a target factor
$0<r<1$, solving $\rho\leq r$ gives
\[
 r>\frac{\eta L}{2-\eta L},\qquad
 m\geq\frac{1}{\mu\eta\{r-\eta L/(2-\eta L)\}} .
\]
For example, at $\eta=1/(2L)$ the bound approaches $1/3$ as $m$
increases. Thus this bound cannot guarantee a factor of $1/4$ in a
single epoch at that step size. Two epochs of $\lceil12\kappa\rceil$
steps each give the desired factor, since each reduces the expected
squared gradient norm by at least half.

\paragraph{Accuracy and work.}
Let $G_0=\norm{\nabla F(w_0)}^2$ and fix $0<\eps^2<G_0$.
With the parameters in Theorem~\ref{thm:epoch}, we can achieve
$\E\norm{\nabla F(w_S)}^2\leq\eps^2$ in $S$ complete epochs using
$N$ component-gradient evaluations, where
\begin{equation}\label{eq:work}
 S=\left\lceil\log_2(G_0/\eps^2)\right\rceil,\qquad
 N=S\{n+2(m-1)\}.
\end{equation}
Each epoch uses $n$ evaluations for the initial full gradient and
two for each of the $m-1$ sampled differences. Cauchy--Schwarz also
gives $\E\norm{\nabla F(w_S)}\leq\eps$. For an objective target
$\tau>0$, the strong convexity bound in the proof gives
\[
 \E h(w_S)\leq \frac{1}{2\mu}\E\norm{\nabla F(w_S)}^2 .
\]
Choosing $\eps^2=2\mu\tau$ therefore ensures $\E h(w_S)\leq\tau$.
A known positive lower bound on $\mu$ can replace $\mu$ both here
and in the choice of epoch length.

The first full pass in \eqref{eq:work} supplies $G_0$. If
$G_0\leq\eps^2$, we can return $w_0$ after that pass. Checking the
exact gradient norm at the final output $w_S$ can cost another $n$
evaluations.

\paragraph{Selecting the output in advance.}
Independence lets us draw $J_s$ before starting the epoch. If
$J_s=j\geq1$, reaching $x_j$ takes the initial full-gradient step
and $j-1$ sampled differences. Later draws have no effect on $x_j$.
If $J_s=0$, the output is $x_0$. For an implementation that computes
the full gradient even in this case, the expected number of
component-gradient evaluations per epoch is
\[
 \frac1m\sum_{j=0}^{m-1}\bigl(n+2\max\{j-1,0\}\bigr)
 = n+\frac{(m-1)(m-2)}{m},\qquad m\geq2 .
\]
Stopping as soon as the selected point is available preserves the
distribution of the restart points and requires $O(d)$ auxiliary
storage. Equation~\eqref{eq:work} gives the deterministic cost of
running every epoch to completion.

In the quadratic example, the direction vanishes at $x=1$ on one
branch. If that point is selected, the next epoch starts with the
true gradient there. It is this recomputed gradient that sets the
scale of the error bound in \eqref{eq:bound} for the new epoch.

\section{Recommended reading}

\paragraph{Variance-reduction methods.}
Basic guarantees \cite{ghadimi2013,gower2020,unifiedsgd2020}; gradient memories and control
variates \cite{sag2012,sdca2013,svrg2013,s2gd2013,saga2014,finito2014,proxsvrg2014}; sampling and acceleration \cite{catalyst2015,katyusha2016,svrgpp2016,katyushax2018,sagasampling2019,jacsketch2018,svrgsd2018,loopless2019,looplesssampling2021}; nonconvex and recursive
estimators \cite{reddi2016,allenzhu2016,natasha2017,sarah2017,isarah2018,scsg2017,spider2018,snvrg2018,spiderboost2019,proxsarah2020,zerosarah2021,page2021,nonconvexsampling2019}; momentum and adaptive schedules \cite{storm2019,hybrid2019,stormplus2021,superadam2021,metastorm2022,adaspider2022,jiang_adaptive2024,adasvrg2021,almosttune2020,adaptiveextra2022,alfpg2026};
second-order extensions \cite{ssrgd2019,natasha22018,svrc2019,svrcnewton2018}; lower bounds \cite{lower2023}.

\paragraph{Compositional optimization.}
Two-level  approximation \cite{scgd2014,asc2017,nasa2020,nearlyeasy2020}; finite-sum and recursive
estimators \cite{lian2017,compavg2018,civr2019,sarahcomp2019}; multilevel tracking \cite{nested2019,jiang_multilevel2022,levelindependent2020,jiang_revisiting2025};
coupled and partially observed blocks \cite{fccotheory2022,jiang_msvr2022,weakcomp2023,jiang_fcco2026,momentumcomp2025}; projection-free
methods \cite{vrfw2016,projectioncomp2022,jiang_projection2024,scgpp2019,jiang_projection2026}; statistical-model applications and federated
extensions \cite{jiang_models2023,fednest2022,jiang_models2026,localcomp2022}.

\paragraph{Sign-based optimization.}
Quantization, signSGD, majority voting, and error feedback \cite{qsgd2017,terngrad2017,signsgd2018,majority2019,errorfeedback2019};
variance-reduced sign updates and Lion \cite{jiang_sign2024,lion2023,jiang_lion2026}; compressed gradient
tracking \cite{diana2019,marina2021,jiang_distributed2026,ef212021,dasha2022}. Related distributed control-variate methods include
SCAFFOLD, FedPAGE, decentralized hybrid estimators, and ProxSkip \cite{scaffold2020,fedpage2021,hybriddecentral2021,proxskip2022}.

\paragraph{Minimax optimization.}
Finite-sum saddle-point methods, matrix games, and variance-reduced
extragradient \cite{saddle2016,matrixgames2019,svre2019,catalystminimax2020}; recursive, hybrid, adaptive, and decentralized
nonconvex minimax methods \cite{sreda2020,hybridminimax2020,adgda2023,dream2024}; a variational-inequality treatment \cite{vi2022}.

% References numbered in order of first citation.

\end{document}